\documentclass[11pt,a4paper]{article}

\usepackage[T1]{fontenc}
\usepackage[utf8]{inputenc}
\usepackage{lmodern}
\usepackage{amssymb,amsmath,amsthm}
\usepackage{url}
\usepackage{hyperref}
\usepackage[margin=2.5cm]{geometry}
\usepackage{enumitem}

\newtheorem{theorem}{Theorem}
\newtheorem{lemma}{Lemma}[section]
\newtheorem{proposition}[lemma]{Proposition}
\newtheorem{corollary}[lemma]{Corollary}
\newtheorem{conjecture}[lemma]{Conjecture}
\newtheorem*{theoremE}{Theorem E}
\newtheorem*{theoremKW}{Theorem KW}
\newtheorem*{theoremS}{Theorem S}
\newtheorem*{theoremW}{Theorem W}
\theoremstyle{definition}
\newtheorem{definition}[lemma]{Definition}
\theoremstyle{remark}
\newtheorem{remark}[lemma]{Remark}
\newtheorem{example}[lemma]{Example}

\providecommand{\doi}[1]{DOI:~\texttt{#1}}
\newcommand{\N}{\mathbb{N}}
\newcommand{\Z}{\mathbb{Z}}
\providecommand{\C}{}\renewcommand{\C}{\mathbb{C}}
\newcommand{\ba}{\mathbf{a}}
\newcommand{\bm}{\mathbf{m}}
\renewcommand{\Re}{\operatorname{Re}}
\newcommand{\Res}{\operatorname*{Res}}
\newcommand{\Hilb}{\operatorname{Hilb}}
\newcommand{\nsd}{\gcd}

\hypersetup{
  colorlinks=true,
  linkcolor=blue,
  citecolor=blue,
  urlcolor=blue,
  pdftitle={On the summatory function of d(a;n^k) and rings of invariants of cyclic groups},
  pdfauthor={Oleg Sinyavsky, Yurii Arkatov, Olena Heorhalina}
}

\title{On the summatory function of \texorpdfstring{$d(\mathbf{a};n^k)$}{d(a;n\^{}k)} and rings of invariants of cyclic groups}

\author{Oleg Sinyavsky\thanks{Corresponding author. Email: \texttt{osin48@ukr.net}},
	Yurii Arkatov, Olena Heorhalina}

\date{}

\begin{document}
\maketitle

\begin{abstract}
We study the number of ordered representations
$n^k=n_1^{a_1}\cdots n_r^{a_r}$ and the summatory function
$S_{\ba,k}(x)$ of the associated arithmetic function $\tau_{\ba,k}(n)$.
To our knowledge, the problem has not been studied before for arbitrary
$\ba$ and $k$. We observe that the local
Euler factor of $\tau_{\ba,k}$ coincides with the Hilbert series of the
invariant ring of a diagonal action of the cyclic group $\mu_k$; the
grading of this ring is determined by the exponents $a_i$, not only by their
residues modulo $k$. We obtain an explicit polynomial $N_{\ba,k}(u)$
whose cyclotomicity decides whether the Dirichlet series is a
finite product of integer powers of $\zeta(js)$ or has the line
$\Re s=0$ as a natural boundary. We show that the complete intersection
property of the invariant ring is sufficient for such a factorization,
while the Gorenstein property is necessary; the latter is expressed as
a divisibility condition involving the exponents and their greatest
common divisors with $k$. For $r=2$, the three
properties are equivalent and the Dirichlet series is found in closed
form, while for every $r\ge3$ we provide examples
showing that both implications are strict. For $r=3$ we give an
explicit criterion for the complete intersection property and, for
prime $k$, reduce the gap between the properties to an explicit class of
triples. For zeta-factorizable tuples,
we derive an asymptotic formula for $S_{\ba,k}(x)$; assuming
$\tau_{\ba,k}(p)\ge1$, we also obtain an asymptotic formula for the sum
of $\Omega(\tau_{\ba,k}(n))$. For the representations
$n^2=n_1n_2^2n_3^3$, we determine the exact coefficients of $x\log x$,
$x$, and $x^{1/2}$.
\end{abstract}



\tableofcontents
\newpage

\section{Introduction}

Let $\ba=(a_1,\dots,a_r)$ be a tuple of positive integers, $r\ge2$.
Denote by $d(\ba;m)$ the number of ordered tuples of positive integers
$(n_1,\dots,n_r)$ for which
\begin{equation}\label{eq:repr}
  m=n_1^{a_1}\cdots n_r^{a_r}.
\end{equation}
The sum $\sum_{m\le x}d(\ba;m)$ is the subject of the asymmetric
multidimensional divisor problem. The Dirichlet series for $d(\ba;m)$
equals $\prod_{i=1}^r\zeta(a_is)$, and the residues at the poles
$1/a_i$ determine the main terms of the asymptotic formulas. Estimates
of the remainder $\Delta(\ba;x)$ are connected with estimates of
exponential sums \cite{Kratzel}; mean-value estimates are treated
in \cite{CTZ16,Ivic87}. The case $\ba=(1,1,2)$ and the related problem
on unitary factors were studied in \cite{Wu98,ZhaiCao98,Zhai00,Liu10}.

In this paper the argument of the divisor function is a perfect power.
Put
\begin{equation}\label{eq:tau}
  \tau_{\ba,k}(n):=d(\ba;n^k),\quad k\in\N,\qquad
  S_{\ba,k}(x):=\sum_{n\le x}\tau_{\ba,k}(n).
\end{equation}

Several special cases are known. For $d(n^2)$ the Dirichlet series
equals $\zeta^3(s)/\zeta(2s)$; a refinement of the asymptotics under
the Riemann hypothesis and the assumption that all non-trivial zeros of
$\zeta(s)$ are simple was obtained in \cite{VS26}. For $d(n^3)$ the
formula $\sum_{n\le x}d(n^3)=xP_3(\log x)+O(x^{1/2}\log^5x)$, where
$P_3$ has degree three, is known \cite[Proposition~4]{JS13}. The case
$\ba=(1,2,3)$, $k=2$ was considered in \cite{SinDiss}; below its
asymptotic formula is derived from the general result, and the exact
coefficients of $x\log x$, $x$ and $x^{1/2}$ are determined. To our
knowledge, the general problem of the asymptotics of $S_{\ba,k}(x)$ and
the structure of the Dirichlet series of the function $\tau_{\ba,k}$
for arbitrary $\ba$ and $k$ has not been considered before. A related
problem, namely the number of tuples $(u_1,\dots,u_r)$ with $u_i\le H$ whose
product is a perfect $k$-th power, was studied in \cite{BKS21}; there
all exponents are equal to $1$ and the summation is over a cube, whereas
in our problem it is the number $n=\bigl(\prod_in_i^{a_i}\bigr)^{1/k}$
itself that is bounded.

The value of the multiplicative function $\tau_{\ba,k}(p^e)$ does not
depend on the prime $p$. Such functions were studied by Knopfmacher
and Ridley \cite{KR74}. Subbarao \cite[Theorem~2]{Sub04} obtained a
formal expansion of the Dirichlet series of an integer-valued function
of this class into an infinite product $\prod_{j\ge1}\zeta(js)^{b_j}$
with integer exponents. The distribution of values of functions with
$f(p)=1$ in short intervals was considered in \cite{Bor17}, exponential
divisors were studied in \cite{Toth04}, and sums $\Omega(b(n))$ in
\cite{Sin26}. For our family a different question arises: for which
exponents does the expansion contain only finitely many factors? By
Estermann's theorem \cite{Est28} (see also \cite{Dah52,BSP07,Del13})
the answer determines the possibility of a meromorphic continuation
across the line $\Re s=0$.

The central object of the study is the structure of the Dirichlet
series $F_{\ba,k}(s)=\sum_{n\ge1}\tau_{\ba,k}(n)n^{-s}$. The starting
point is the simple observation (Lemma~\ref{lem:hilb}): the local
factor of this series coincides with the Hilbert series of the
invariant ring $R_{\ba,k}=\C[x_1,\dots,x_r]^{\mu_k}$, where the cyclic
group $\mu_k$ acts diagonally by the rule $x_i\mapsto\xi^{a_i}x_i$,
$\xi\in\mu_k$. The grading of the ring $R_{\ba,k}$ is given by the
weights $a_i$, so it depends on the exponents themselves and not only
on their residues modulo $k$. It is exactly this connection that allows
one to reduce the question of zeta-factorizability to the
cyclotomicity of an explicitly constructed polynomial and to apply the
criteria of complete intersection and the Gorenstein property. Complete
intersections among the invariant rings of abelian groups were
classified in \cite{Wat80}; a necessary condition for finite groups was
established in \cite{KW82}. The relation between cyclotomic Hilbert series
and complete intersections is studied in
\cite{BD21,HU25,HY26}. In particular, the implication from
cyclotomicity to the Gorenstein property for graded Cohen--Macaulay
domains is known \cite[Proposition~2.7]{BD21}.

The main results of the paper are as follows.
\begin{enumerate}
\item For every tuple $\ba$ and every $k\in\N$ we construct an explicit
polynomial $N_{\ba,k}(u)$ with non-negative integer coefficients whose
cyclotomicity separates the two possible types of behaviour of
$F_{\ba,k}(s)$: either it is a finite product of integer powers of
$\zeta(js)$, or the line $\Re s=0$ is its natural boundary
(Theorem~\ref{thm:structure}).
\item We relate this dichotomy to the structure of the invariant ring
$R_{\ba,k}$: the complete intersection property is sufficient for
zeta-factorizability, and the Gorenstein property is necessary (the
second implication is a special case of \cite[Proposition~2.7]{BD21}).
The Gorenstein property is expressed by an explicit divisibility
condition which is valid also for actions containing pseudoreflections
(Lemma~\ref{lem:gor}). For $r=2$ the three properties coincide and the
Dirichlet series is found in closed form (Corollary~\ref{cor:r2}); for
every $r\ge3$ both implications are strict (Theorem~\ref{thm:criterion}).
For $r=3$ we give an explicit criterion for the complete intersection
property together with the corresponding Dirichlet series
(Theorem~\ref{thm:r3}), prove that the three properties coincide for
$k=2$, and for prime $k$ reduce the remaining gap to triples with
$k\nmid a_1a_2a_3$ and, for $k\ge5$, $a_1+a_2+a_3\ge3k$
(Propositions~\ref{prop:r3k2} and~\ref{prop:r3prime}); the remaining
case is covered by Conjecture~\ref{conj:r3}.
\item For zeta-factorizable tuples the asymptotics of $S_{\ba,k}(x)$ is
reduced to an asymmetric divisor problem; for arbitrary tuples with
$\tau_{\ba,k}(p)\ge1$ we obtain the main term $xP_{c-1}(\log x)$ and the
asymptotics of the sum of $\Omega(\tau_{\ba,k}(n))$
(Theorem~\ref{thm:asympt}, Corollary~\ref{cor:omega}).
\end{enumerate}

Without loss of generality (Remark~\ref{rem:norm}) we assume that
\begin{equation}\label{eq:norm}
  \nsd(a_1,\dots,a_r,k)=1.
\end{equation}
Let $g_i=\nsd(a_i,k)$, $e_i=a_i/g_i$,
$h_i=\nsd\bigl(k,\{a_l:l\ne i\}\bigr)$ and
\[
  F_{\ba,k}(s)=\sum_{n\ge1}\frac{\tau_{\ba,k}(n)}{n^s},\qquad
  \rho_\ba(N)=\Bigl|\Bigl\{\bm\in\Z_{\ge0}^r:\ \sum_ia_im_i=N\Bigr\}\Bigr|.
\]

\begin{definition}\label{def:zf}
A tuple $(\ba;k)$ satisfying \eqref{eq:norm} will be called
\emph{zeta-factorizable} if there exist an integer $J\ge1$ and integers
$c_1,\dots,c_J$ such that for $\Re s>1$
\[
  F_{\ba,k}(s)=\prod_{j=1}^J\zeta(js)^{c_j},
\]
that is, the Dirichlet series of the function $\tau_{\ba,k}$ is a
finite product of integer powers of the functions $\zeta(js)$.
\end{definition}

For example, for $(1,1;2)$ we have $F(s)=\zeta^3(s)/\zeta(2s)$, so this
tuple is zeta-factorizable, while for $(1,1;3)$ (the function $d(n^3)$)
no such expansion exists (Example~\ref{ex:d2d3}).

\begin{theorem}\label{thm:structure}
Assume \eqref{eq:norm}. There exists a polynomial
$N_{\ba,k}\in\Z_{\ge0}[u]$, $N_{\ba,k}(0)=1$,
$N_{\ba,k}(1)=k^{r-1}/\prod_ig_i$, such that for $\Re s>1$
\[
  F_{\ba,k}(s)=\prod_{i=1}^r\zeta(e_is)\prod_pN_{\ba,k}(p^{-s}).
\]
Moreover, $F_{\ba,k}(s)=\zeta(s)^cG_{\ba,k}(s)$, where $c=\rho_\ba(k)$,
the Dirichlet series for $G_{\ba,k}$ converges absolutely for
$\Re s>1/2$ and $G_{\ba,k}(1)>0$. The tuple $(\ba;k)$ is
zeta-factorizable if and only if $N_{\ba,k}$ is a product of cyclotomic
polynomials. Otherwise $F_{\ba,k}$ extends meromorphically to $\Re
s>0$, and the line $\Re s=0$ is its natural boundary.
\end{theorem}

\begin{theorem}\label{thm:criterion}
Assume \eqref{eq:norm}.

\textup{(i)} If $R_{\ba,k}$ is a complete intersection with generator
degrees $d_1,\dots,d_\nu$ and relation degrees $b_1,\dots,b_{\nu-r}$, then
the tuple $(\ba;k)$ is zeta-factorizable and
\[
  F_{\ba,k}(s)=\frac{\prod_{j=1}^\nu\zeta(d_js)}{\prod_{l=1}^{\nu-r}\zeta(b_ls)}.
\]

\textup{(ii)} If the tuple $(\ba;k)$ is zeta-factorizable, then
$R_{\ba,k}$ is a Gorenstein ring. The Gorenstein property of the ring
$R_{\ba,k}$ is equivalent to the condition $k\mid\sum_ia_ih_i$.

\textup{(iii)} For $r=2$ the three properties (complete
intersection, zeta-factorizability and the Gorenstein property) are
equivalent; the criterion is $k\mid a_1\nsd(k,a_2)+a_2\nsd(k,a_1)$,
and in this case $F_{\ba,k}(s)$ is given explicitly by
Corollary~\ref{cor:r2}.

\textup{(iv)} For every $r\ge3$ both implications are strict. In
particular, $(1,1,4;3)$ and $(1,1,2m+1,2m+3;2)$, $m\ge0$, are
zeta-factorizable but their rings are not complete intersections,
while the tuples $(1,1,1;3)$ and $(1,1,1,1;2)$ have Gorenstein rings
but are not zeta-factorizable.
\end{theorem}

In Section~\ref{sec:prelim} the formula for the local factor is
established; in Sections~\ref{sec:structure} and~\ref{sec:criterion}
Theorems~\ref{thm:structure} and~\ref{thm:criterion} are proved;
Section~\ref{sec:r3} treats the case $r=3$. In Section~\ref{sec:asympt} the
asymptotics of $S_{\ba,k}(x)$ is reduced to the asymmetric divisor
problem. Section~\ref{sec:example} is devoted to the exact coefficients
for $(\ba;k)=(1,2,3;2)$; in Section~\ref{sec:discussion} open questions
are formulated.

\section{Preliminaries}\label{sec:prelim}

\subsection{Multiplicativity and the local factor}

\begin{lemma}\label{lem:mult}
The function $\tau_{\ba,k}$ is multiplicative, and
$\tau_{\ba,k}(p^e)=\rho_\ba(ke)$ for every prime $p$ and $e\ge0$.
\end{lemma}

\begin{proof}
Write $n=\prod_pp^{\nu_p}$. Each $n_i$ in a representation of $n^k$
contains only the prime divisors of $n$. For $m_i(p)=v_p(n_i)$,
identity \eqref{eq:repr} with $m=n^k$ is equivalent to the conditions
$\sum_ia_im_i(p)=k\nu_p$ for all $p\mid n$. The choices for different
$p$ are independent, therefore
$\tau_{\ba,k}(n)=\prod_{p\mid n}\rho_\ba(k\nu_p)$.
\end{proof}

\begin{remark}\label{rem:norm}
If $\delta=\nsd(a_1,\dots,a_r,k)>1$, then
$\tau_{\ba,k}=\tau_{\ba/\delta,k/\delta}$: both sides of the identity
are perfect $\delta$-th powers and have the same positive roots.
\end{remark}

By Lemma~\ref{lem:mult} we have
\begin{equation}\label{eq:euler}
  F_{\ba,k}(s)=\prod_ph_{\ba,k}(p^{-s}),\qquad
  h_{\ba,k}(u)=\sum_{e\ge0}\rho_\ba(ke)u^e.
\end{equation}
Since $\sum_{N\ge0}\rho_\ba(N)t^N=\prod_i(1-t^{a_i})^{-1}$, the
root-of-unity filter gives
\begin{equation}\label{eq:filter}
  h_{\ba,k}(t^k)=\frac1k\sum_{j=0}^{k-1}\prod_{i=1}^r
  \bigl(1-\omega^{ja_i}t^{a_i}\bigr)^{-1},\qquad\omega=e^{2\pi i/k}.
\end{equation}

\begin{lemma}\label{lem:rational}
Under condition \eqref{eq:norm} put
$Q_i(t)=(1-t^{ka_i/g_i})/(1-t^{a_i})=\sum_{l=0}^{k/g_i-1}t^{a_il}$ and
$Q(t)=\prod_iQ_i(t)=\sum_{n\ge0}q_nt^n$. Then
\[
  h_{\ba,k}(u)=\frac{N_{\ba,k}(u)}{\prod_i(1-u^{e_i})},\qquad
  N_{\ba,k}(u)=\sum_{e\ge0}q_{ke}u^e.
\]
The coefficients of $N_{\ba,k}$ are non-negative integers,
$N_{\ba,k}(0)=1$ and $N_{\ba,k}(1)=k^{r-1}/\prod_ig_i$.
\end{lemma}

\begin{proof}
For $u=t^k$ we have $(1-t^{a_i})^{-1}=Q_i(t)/(1-u^{e_i})$. The
denominator depends only on $t^k$, so in the numerator it suffices to
take the $k$-section of $Q$; then $q_n\ge0$, $q_0=1$. Next,
$N_{\ba,k}(1)=k^{-1}\sum_{j=0}^{k-1}Q(\omega^j)$. The geometric sum
$Q_i(\omega^j)$ equals $k/g_i$ if $k\mid ja_i$, and zero otherwise.
For a nonzero product one needs $k/\nsd(j,k)$ to divide all the $a_i$.
Under condition \eqref{eq:norm} this is possible only for $j=0$.
Hence $N_{\ba,k}(1)=Q(1)/k$.
\end{proof}

\subsection{Hilbert series and complete intersections}

Let $S=\C[x_1,\dots,x_r]$ and let $\xi\in\mu_k$ act by the rule
$x_i\mapsto\xi^{a_i}x_i$. The monomials $x^{\bm}$ with
$k\mid\sum_ia_im_i$ form a basis of $R_{\ba,k}=S^{\mu_k}$. Put
$\deg x^{\bm}=k^{-1}\sum_ia_im_i$. This is the $k$-th Veronese
subalgebra of the ring $S$ with weights $\deg x_i=a_i$ and a
renormalized grading. We write the Hilbert series as
$\Hilb(R,u)=\sum_{e\ge0}\dim_\C(R_e)u^e$.

\begin{lemma}\label{lem:hilb}
$\Hilb(R_{\ba,k},u)=h_{\ba,k}(u)$.
\end{lemma}

\begin{proof}
A basis of the homogeneous component of degree $e$ is formed by the
monomials with $\sum_ia_im_i=ke$, whose number is $\rho_\ba(ke)$.
\end{proof}

Both quantities in Lemma~\ref{lem:hilb} count the solutions of the
equation $\sum_ia_im_i=ke$. The point of this identification is that it
allows one to apply to $h_{\ba,k}$ the
structure theorems on invariant rings (the Koszul complex, the
theorems of Stanley, Watanabe, Kac--Watanabe), which have no direct
analogues in the language of generating functions. It is in this way
that Theorem~\ref{thm:criterion} is obtained.

\begin{remark}\label{rem:grading}
The group action depends only on the residues $a_i\bmod k$, whereas
the grading depends on the $a_i$ themselves. Thus $(1,1,1;3)$ and
$(1,1,4;3)$ define the same ring as an algebra, but the corresponding
numerators are $1+7u+u^2$ and $(1+u+u^2)^2$. Only the latter is a
product of cyclotomic polynomials (Example~\ref{ex:r3}).
\end{remark}

\begin{definition}
A graded algebra $R$ of dimension $r$ is a \emph{complete intersection}
if
\[
  R\cong\C[y_1,\dots,y_\nu]/(f_1,\dots,f_{\nu-r}),
\]
where the variables
and relations are homogeneous of positive degrees $d_j$ and $b_l$
respectively.
\end{definition}

\begin{remark}\label{rem:ci-grading}
For a positively graded finitely generated algebra $R$ with $R_0=\C$,
minimal systems of generators and relations can be chosen homogeneous
(the graded Nakayama lemma \cite[\S\,1.5]{BH93}). The complete
intersection property does not depend on the choice of grading. For
$R_{\ba,k}$ the generators can be chosen among monomials and the
relations among binomials; the degrees $d_j$, $b_l$ are natural. In a
polynomial ring, an ideal of height $\nu-r$ generated by $\nu-r$
homogeneous elements of positive degrees is generated by a regular
sequence \cite[\S\,2.1]{BH93}. The Euler characteristic of the Koszul
complex gives
\begin{equation}\label{eq:koszul}
  \Hilb(R,u)=\frac{\prod_{l=1}^{\nu-r}(1-u^{b_l})}{\prod_{j=1}^\nu(1-u^{d_j})}.
\end{equation}
Hence the numerator of the reduced Hilbert series of a complete
intersection is a product of cyclotomic polynomials. Such a series will
be called \emph{cyclotomic}.
\end{remark}

\begin{theoremKW}[Kac, Watanabe~\cite{KW82}]
If $G\subset GL(n,\C)$ is finite and $\C[x_1,\dots,x_n]^G$ is a
complete intersection, then $G$ is generated by elements $\sigma$ with
$\operatorname{rank}(\sigma-I)\le2$. For abelian groups a complete
classification was obtained in \cite{Wat80}.
\end{theoremKW}

Invariant rings of finite groups over $\C$ are Cohen--Macaulay rings
\cite{HE71}. We shall use two criteria.

\begin{theoremS}[Stanley~\cite{Sta78}]
Let $R=\bigoplus_{n\ge0}R_n$ be a finitely generated graded
Cohen--Macaulay domain of dimension $d$ with $R_0=\C$. Then $R$ is a
Gorenstein ring if and only if
$\Hilb(R,1/u)=(-1)^du^{\lambda}\Hilb(R,u)$ for some $\lambda\in\Z$.
\end{theoremS}

\begin{theoremW}[Watanabe~\cite{Wat74a,Wat74b}]
If a finite group $G\subset GL(n,\C)$ contains no pseudoreflections,
its invariant ring is a Gorenstein ring if and only if
$G\subset SL(n,\C)$.
\end{theoremW}

\subsection{Estermann's theorem}

\begin{theoremE}[Estermann~\cite{Est28}; see also \cite{Dah52,BSP07}]
For $h\in\Z[u]$, $h(0)=1$, the product $\prod_ph(p^{-s})$ converges
absolutely for $\Re s>1$ and extends meromorphically to $\Re s>0$. If
$h(u)=\prod_m(1-u^m)^{\gamma_m}$ with integer $\gamma_m$, only
finitely many of which are nonzero, then the product equals
$\prod_m\zeta(ms)^{-\gamma_m}$ and is meromorphic on the whole plane.
Otherwise the line $\Re s=0$ is a natural boundary.
\end{theoremE}

For $m\ge2$ we have $\Phi_m(u)=\prod_{d\mid m}(1-u^d)^{\mu(m/d)}$,
while $\Phi_1(u)=u-1$. Hence such a finite decomposition for a
normalized $h$ is equivalent to a decomposition into cyclotomic
factors with the corresponding normalization of signs. By Kronecker's
theorem, a monic integer polynomial all of whose roots lie on the
unit circle is a product of cyclotomic polynomials.

\begin{example}\label{ex:d2d3}
For $(1,1;2)$ we have $Q=(1+t)^2$, $N=1+u$ and
$F(s)=\zeta^3(s)/\zeta(2s)$. For $(1,1;3)$ we have $N=1+2u$, therefore
the Dirichlet series of the function $d(n^3)$ has the natural boundary
$\Re s=0$.
\end{example}

\section{Structure of the Dirichlet series}\label{sec:structure}

\begin{proof}[Proof of Theorem~\textup{\ref{thm:structure}}]
By Lemmas~\ref{lem:mult} and~\ref{lem:rational}, for $\Re s>1$ we have
\[
  F_{\ba,k}(s)=\prod_i\zeta(e_is)\,P_{\ba,k}(s),\qquad
  P_{\ba,k}(s)=\prod_pN_{\ba,k}(p^{-s}),
\]
where the product $P_{\ba,k}$ converges absolutely since
$N_{\ba,k}(0)=1$. The remaining properties of $N_{\ba,k}$ were
established in Lemma~\ref{lem:rational}.

For $c=\rho_\ba(k)$ introduce
$g(u)=(1-u)^ch_{\ba,k}(u)=1+\sum_{e\ge2}\beta_eu^e$. From
$\rho_\ba(N)\le(N+1)^r$ we have $|\beta_e|\le2^c(ke+1)^r(e+1)$.
Therefore $\sum_p\sum_{e\ge2}|\beta_e|p^{-e\sigma}<\infty$ for
$\sigma>1/2$. The Dirichlet series for
$G_{\ba,k}(s)=\prod_pg(p^{-s})$ converges absolutely in this
half-plane, and $F_{\ba,k}=\zeta^cG_{\ba,k}$ for $\Re s>1$. Since
$g(1/p)>0$ for every prime $p$, absolute convergence gives
$G_{\ba,k}(1)>0$.

Apply Theorem~E to $N_{\ba,k}$. In the cyclotomic case
$N_{\ba,k}(u)=\prod_d(1-u^d)^{\gamma_d}$, whence
\begin{equation}\label{eq:zetaprod}
  F_{\ba,k}(s)=\prod_{i=1}^r\zeta(e_is)\prod_{d\ge1}\zeta(ds)^{-\gamma_d}.
\end{equation}
Conversely, if $F_{\ba,k}$ is a finite zeta-product, then so is
$P_{\ba,k}=F_{\ba,k}/\prod_i\zeta(e_is)$, and Theorem~E excludes the
non-cyclotomic case. If $N_{\ba,k}$ is not cyclotomic, Theorem~E gives
a meromorphic continuation of $P_{\ba,k}$ to $\Re s>0$ with the line
$\Re s=0$ as its natural boundary. A continuation of $F_{\ba,k}$ through any point of
this line would continue $P_{\ba,k}$ as well, since
$\prod_i\zeta(e_is)$ is meromorphic and not identically zero.
\end{proof}

\begin{remark}
The exponents in a finite zeta-product are unique. If
$N_{\ba,k}=\prod_m\Phi_m^{b_m}$, then
$\gamma_d=\sum_{m\ge2:\,d\mid m}b_m\mu(m/d)$; the factor $\Phi_1$ is
absent because $N_{\ba,k}(1)>0$. The order of the pole of $F_{\ba,k}$ at $s=1$ (equal to $0$ if there is
no pole) is $|\{i:e_i=1\}|-\gamma_1=\rho_\ba(k)$;
this is also the coefficient of $u$ in $h_{\ba,k}(u)$.
\end{remark}

\begin{example}\label{ex:table}
We list exact identities following from Lemma~\ref{lem:rational}.
\begin{center}
\begin{tabular}{lclll}
\hline
$\ba$ & $k$ & $(e_i)$ & $N_{\ba,k}(u)$ & $F_{\ba,k}(s)$ or natural boundary\\ \hline
$(1,1)$ & $2$ & $(1,1)$ & $1+u$ & $\zeta^3(s)/\zeta(2s)$\\
$(1,2)$ & $3$ & $(1,2)$ & $1+u+u^2$ & $\zeta^2(s)\zeta(2s)/\zeta(3s)$\\
$(2,3)$ & $2$ & $(1,3)$ & $1$ & $\zeta(s)\zeta(3s)$\\
$(1,2,3)$ & $2$ & $(1,1,3)$ & $1+u^2$ & $\zeta^2(s)\zeta(2s)\zeta(3s)/\zeta(4s)$\\
$(1,1,1,3)$ & $2$ & $(1,1,1,3)$ & $(1+u)^3$ & $\zeta^6(s)\zeta(3s)/\zeta^3(2s)$\\
$(1,1)$ & $3$ & $(1,1)$ & $1+2u$ & $\Re s=0$\\ \hline
\end{tabular}
\end{center}
\end{example}

\section{The zeta-factorizability criterion}\label{sec:criterion}

\subsection{Complete intersections}

\begin{proof}[Proof of Theorem~\textup{\ref{thm:criterion}(i)}]
For a complete intersection, by Lemma~\ref{lem:hilb} and
\eqref{eq:koszul} the local factor equals
$\prod_l(1-u^{b_l})/\prod_j(1-u^{d_j})$. Multiplication over the primes
in \eqref{eq:euler} gives the stated zeta-product. The degrees are
natural by the definition of the grading.
\end{proof}

\begin{example}\label{ex:123}
For $(1,2,3;2)$ the action is given by the transformation
$(x,y,z)\mapsto(-x,y,-z)$. The invariants are generated by the
monomials $y$, $x^2$, $xz$, $z^2$ of degrees $1,1,2,3$ with the single
relation $(xz)^2=x^2z^2$ of degree~$4$. Hence
$F(s)=\zeta^2(s)\zeta(2s)\zeta(3s)/\zeta(4s)$.
\end{example}

\subsection{The Gorenstein property}

\begin{lemma}\label{lem:gor}
Under condition \eqref{eq:norm} the ring $R_{\ba,k}$ is a Gorenstein
ring if and only if $k\mid\sum_ia_ih_i$.
\end{lemma}

\begin{proof}
Let $\xi$ be a generator of $\mu_k$ and let $G\subset\mathrm{GL}(r,\C)$ be
the image of the action, consisting of the matrices
$g_t=\operatorname{diag}(\xi^{ta_1},\ldots,\xi^{ta_r})$,
$t\in\Z/k\Z$. Condition \eqref{eq:norm} makes the action faithful, so
$G\cong\mu_k$.

Let $H_i$ be the set of elements that act as the identity outside the
$i$-th coordinate. Then $g_t\in H_i$ if and only if $ta_l\equiv0\pmod k$
for every $l\ne i$. If $D_i=\gcd_{l\ne i}a_l$, this is equivalent to
$tD_i\equiv0\pmod k$: the forward implication follows from B\'ezout's
identity $D_i=\sum_{l\ne i}c_la_l$, and the converse holds because each
$a_l$ is a multiple of $D_i$. The set of such $t$ is the annihilator of
$D_i$ in $\Z/k\Z$, a subgroup of order $h_i=\gcd(k,D_i)$, generated by
$k/h_i$. Thus $|H_i|=h_i$.

The element $g_{sk/h_i}$ multiplies $x_i$ by $\xi^{sa_ik/h_i}$, a power
of the primitive $h_i$-th root of unity $\xi^{k/h_i}$. As $s$ runs
through $0,\ldots,h_i-1$ one obtains every $h_i$-th root of unity if and
only if $\gcd(a_i,h_i)=1$. This coprimality holds because
$\gcd(a_i,h_i)=\gcd(a_1,\ldots,a_r,k)=1$ by \eqref{eq:norm}. Hence $H_i$
acts on $x_i$ by all $h_i$-th roots of unity.

Every pseudoreflection of the diagonal group $G$ lies in some $H_i$, and
every nontrivial element of $H_i$ is a pseudoreflection. Matrices
belonging to distinct subgroups $H_i$ move disjoint sets of coordinates,
so a tuple $(g^{(1)},\ldots,g^{(r)})\in\prod_iH_i$ is recovered from the
diagonal entries of the product $g^{(1)}\cdots g^{(r)}$. The
multiplication map $\prod_iH_i\to G$ is therefore injective. Its image
$H$ is the internal direct product of the subgroups $H_i$, has order
$\prod_ih_i$, and is precisely the subgroup generated by the
pseudoreflections. Since $G$ is abelian, $H$ is normal, and $\prod_ih_i$
divides $k$.

A monomial $x^{\bm}$ is fixed by $H_i$ if and only if $h_i\mid m_i$.
Consequently $S^H=\C[X_1,\ldots,X_r]$ with $X_i=x_i^{h_i}$ (a particular
case of the Chevalley--Shephard--Todd theorem). The class of $g_t$
multiplies $X_l$ by $\xi^{ta_lh_l}$.

We claim that the induced action of $G/H$ on
$\C X_1\oplus\dots\oplus\C X_r$ is faithful and contains no
pseudoreflections. Suppose $g_t$ fixes $X_l$ for every $l\ne i$. Then
$\xi^{ta_lh_l}=1$, so $\xi^{ta_l}$ is an $h_l$-th root of unity. Choose
$\eta_l\in H_l$ which multiplies $x_l$ by the same root, and set
$g'=g_t\prod_{l\ne i}\eta_l^{-1}$. For $j\ne i$ the factor $\eta_j^{-1}$
cancels the action of $g_t$ on $x_j$, while $\eta_l$ with $l\ne j$ does
not move $x_j$. Thus $g'$ fixes every coordinate except possibly the
$i$-th, that is, $g'\in H_i\subset H$, and therefore $g_t\in H$.
Applying this to an element which fixes every $X_l$, or all but one of
them, shows that such an element is the identity in $G/H$.

Theorem~W now yields that $S^G=(S^H)^{G/H}$ is Gorenstein if and only
if $G/H$ acts on $\C X_1\oplus\dots\oplus\C X_r$ by matrices of
determinant~$1$. The class of $g_1$ generates $G/H$, and the determinant
of its action on $X_1,\dots,X_r$ equals $\xi^{\sum_ia_ih_i}$. This root
of unity equals $1$ if and only if $k\mid\sum_ia_ih_i$. If the quotient
is trivial, then $g_1\in H$ fixes every $X_i$, so each factor
$\xi^{a_ih_i}$ equals $1$ and the same divisibility holds; in this case
$S^G=S^H$ is a polynomial ring and hence Gorenstein.
\end{proof}

\begin{remark}
If all $h_i=1$, i.e.\ the group contains no pseudoreflections, the
condition of the lemma takes the form $k\mid\sum_ia_i$; this is the
well-known criterion for the Gorenstein property of the cyclic quotient
singularity of type $\frac1k(a_1,\dots,a_r)$ (see \cite{Wat74a},
\cite[\S\,4]{Rei87}). Lemma~\ref{lem:gor} extends it to actions with
pseudoreflections, which arise naturally in our problem.
\end{remark}

\begin{proof}[Proof of Theorem~\textup{\ref{thm:criterion}(ii)}]
This is a special case of \cite[Proposition~2.7]{BD21}. Indeed, a
cyclotomic $N_{\ba,k}$ has only factors $\Phi_m$ with $m\ge2$, each of
which is self-reciprocal. From Lemma~\ref{lem:rational} it follows that
\[
  h_{\ba,k}(1/u)=(-1)^ru^{\sum_ie_i-\deg N_{\ba,k}}h_{\ba,k}(u).
\]
Since $R_{\ba,k}$ is a Cohen--Macaulay domain of dimension $r$
\cite{HE71}, by Lemma~\ref{lem:hilb} and Theorem~S it is Gorenstein.
The arithmetic equivalence is given by Lemma~\ref{lem:gor}.
\end{proof}

\subsection{The case \texorpdfstring{$r=2$}{r=2}}

\begin{proof}[Proof of Theorem~\textup{\ref{thm:criterion}(iii)}]
It remains to show that a Gorenstein ring $R_{\ba,k}$ is a complete
intersection. In the notation of Lemma~\ref{lem:gor} we have
$h_1=\nsd(k,a_2)$, $h_2=\nsd(k,a_1)$, $\ell=|G/H|=k/(h_1h_2)$. The action
of the quotient group is faithful and has determinant~$1$; its
generator matrix has the form
$\operatorname{diag}(\varepsilon,\varepsilon^{-1})$, where
$\varepsilon$ is a primitive $\ell$-th root of unity. The monomial
$X_1^\alpha X_2^\beta$ is invariant if and only if
$\ell\mid\alpha-\beta$. For $\ell=1$ we have a polynomial ring, and for
$\ell\ge2$ we obtain the hypersurface
\[
  R_{\ba,k}=\C[X_1^\ell,X_2^\ell,X_1X_2]\cong\C[U,V,W]/(W^\ell-UV).
\]
In both cases this is a complete intersection. Substituting $h_1$,
$h_2$ into Lemma~\ref{lem:gor} gives the criterion of
Theorem~\ref{thm:criterion}(iii).
\end{proof}

\begin{corollary}\label{cor:r2}
Assume \eqref{eq:norm}, $r=2$ and $k\mid a_1g_2+a_2g_1$. Set
$\ell=k/(g_1g_2)$ and $d=(e_1+e_2)/\ell$. Then $\ell$ and $d$ are
positive integers and
\[
  F_{\ba,k}(s)=\frac{\zeta(e_1s)\,\zeta(e_2s)\,\zeta(ds)}{\zeta((e_1+e_2)s)}.
\]
In particular, $\tau_{\ba,k}(p^\alpha)$ is the coefficient of
$u^\alpha$ in
$(1-u^{e_1+e_2})/\bigl((1-u^{e_1})(1-u^{e_2})(1-u^d)\bigr)$.
\end{corollary}

\begin{proof}
For $r=2$ one has $h_1=g_2$ and $h_2=g_1$. By the proof of
Lemma~\ref{lem:gor} the subgroup $H$ generated by pseudoreflections
satisfies $|H|=h_1h_2$, so $\ell=|G/H|$ is a positive integer. Since
$a_1g_2+a_2g_1=g_1g_2(e_1+e_2)$, the hypothesis (which is the criterion
of Theorem~\ref{thm:criterion}(iii)) is equivalent to
$\ell\mid e_1+e_2$; hence $d$ is a positive integer.

As in the proof of Theorem~\ref{thm:criterion}(iii), write
$X_i=x_i^{h_i}$. If $\ell=1$, then $R_{\ba,k}=\C[X_1,X_2]$. If
$\ell\ge2$, then
\[
  R_{\ba,k}=\C[X_1^\ell,X_2^\ell,X_1X_2]\cong\C[U,V,W]/(W^\ell-UV).
\]
With $\deg x^{\bm}=k^{-1}\sum_ia_im_i$ one finds
\[
\deg(X_1^\ell)=\frac{a_1h_1\ell}{k}=\frac{a_1}{h_2}=e_1,
\]
and likewise $\deg(X_2^\ell)=e_2$. The same computation gives
\[
\frac{a_1h_1}{k}=\frac{e_1}{\ell},\qquad \frac{a_2h_2}{k}=\frac{e_2}{\ell},
\]
so $\deg(X_1X_2)=(e_1+e_2)/\ell=d$ and the relation has degree $\ell d=e_1+e_2$.

For $\ell=1$ one has $d=e_1+e_2$, and the Hilbert series
$1/\bigl((1-u^{e_1})(1-u^{e_2})\bigr)$ coincides with the expression
below. For $\ell\ge2$ formula \eqref{eq:koszul} yields
\[
  \Hilb(R_{\ba,k},u)=\frac{1-u^{e_1+e_2}}{(1-u^{e_1})(1-u^{e_2})(1-u^d)}.
\]
In both cases Lemma~\ref{lem:hilb} and the Euler product
\eqref{eq:euler} give the stated identity.
\end{proof}

\begin{example}
For $(1,1;2)$ we have $\ell=2$, $d=1$ and
$F(s)=\zeta^3(s)/\zeta(2s)$; for $(1,2;3)$ we have $\ell=3$, $d=1$ and
$F(s)=\zeta^2(s)\zeta(2s)/\zeta(3s)$; for $(2,3;2)$ we have $\ell=1$,
$d=4$ and $F(s)=\zeta(s)\zeta(3s)$, in accordance with
Example~\ref{ex:table}.
\end{example}

\subsection{Strictness of the implications for \texorpdfstring{$r\ge3$}{r >= 3}}

\begin{lemma}\label{lem:extend}
If $(\ba;k)$ satisfies \eqref{eq:norm}, then
$\ba^+=(a_1,\dots,a_r,k)$ satisfies this condition with the same $k$.
In this case $N_{\ba^+,k}=N_{\ba,k}$,
$F_{\ba^+,k}=\zeta(s)F_{\ba,k}$ and $R_{\ba^+,k}=R_{\ba,k}[y]$ with
$\deg y=1$. Zeta-factorizability and the Gorenstein property are
preserved in both directions. If the condition of Theorem~KW fails for
the initial action, it fails for the extended one as well.
\end{lemma}

\begin{proof}
For the added coordinate we have $g_{r+1}=k$, $e_{r+1}=1$, $Q_{r+1}=1$.
Hence the numerator is unchanged and the local series is multiplied by
$(1-u)^{-1}$. The new variable is invariant and has degree~$1$. The
old $h_i$ do not change, $h_{r+1}=1$, so the sum in Lemma~\ref{lem:gor}
increases by $k$. The trivial action on the new coordinate does not
change $\operatorname{rank}(\sigma-I)$ for any element.
\end{proof}

\begin{example}\label{ex:r3}
For $(1,1,1;3)$ the group acts by scalar matrices with
determinant~$1$. We have $h_i=1$ and $\sum_ia_ih_i=3$, therefore the
ring is Gorenstein. However, $N(u)=1+7u+u^2$ has the roots
$(-7\pm3\sqrt5)/2$ outside the unit circle. For $(1,1,4;3)$ the action
is the same, but
$N(u)=1+2u+3u^2+2u^3+u^4=(1+u+u^2)^2$. Now
\[
  F(s)=\frac{\zeta^4(s)\zeta(4s)}{\zeta^2(3s)}.
\]
The ring is not a complete intersection, since
$\operatorname{rank}(\xi I-I)=3$ for every nontrivial element. Thus
both implications are strict for $r=3$. A repeated application of
Lemma~\ref{lem:extend} gives examples for every $r>3$.
\end{example}

\begin{proposition}\label{prop:family}
For $m\ge0$ the tuple $\ba=(1,1,2m+1,2m+3)$, $k=2$, is
zeta-factorizable, and
\[
  F_{\ba,2}(s)=\frac{\zeta^3(s)\,\zeta^2((m+1)s)\,\zeta((2m+1)s)\,
  \zeta((2m+3)s)}{\zeta(2s)\,\zeta^2((2m+2)s)},
\]
but $R_{\ba,2}$ is not a complete intersection.
\end{proposition}

\begin{proof}
All $a_i$ are odd; $Q_i(t)=1+t^{a_i}$. For $b=2m+1$ the numerator
$N_{\ba,2}(t^2)$ is the even part of $(1+t)^2(1+t^b)(1+t^{b+2})$. The
product of the even parts plus the product of the odd parts equals
$(1+t^2)(1+t^{2b+2})+2t^{b+1}(1+t^2)=(1+t^2)(1+t^{b+1})^2$. Hence
$N_{\ba,2}(u)=(1+u)(1+u^{m+1})^2$, and Theorem~\ref{thm:structure}
gives the stated formula. The only nontrivial element of the group acts
as $-I$ with $\operatorname{rank}(-I-I)=4>2$, so Theorem~KW applies.
\end{proof}

\begin{example}\label{ex:1111}
For $(1,1,1,1;2)$ the sum $\sum_ia_ih_i=4$ is even, and the ring is
Gorenstein. As an algebra it coincides with the ring of
Proposition~\ref{prop:family} for $m=0$, but has a different grading:
$N(u)=1+6u+u^2$ has the roots $-3\pm2\sqrt2$ outside the unit circle.
Therefore the line $\Re s=0$ is a natural boundary.
\end{example}

Example~\ref{ex:r3}, Lemma~\ref{lem:extend},
Proposition~\ref{prop:family} and Example~\ref{ex:1111} together prove
Theorem~\ref{thm:criterion}(iv).

\section{The case \texorpdfstring{$r=3$}{r=3}}\label{sec:r3}

Throughout this section $r=3$ and \eqref{eq:norm} holds. Put
\[
  P=h_1h_2h_3,\qquad \ell=\frac kP,\qquad w_i=\frac{a_ih_i}{P},\qquad
  \delta_i=\frac{a_ih_i}{k}=\frac{w_i}{\ell}\qquad(i=1,2,3).
\]

\begin{lemma}\label{lem:r3weights}
The numbers $\ell$ and $w_1,w_2,w_3$ are positive integers. In the
notation of the proof of Lemma~\ref{lem:gor}, the variable
$X_i=x_i^{h_i}$ has degree $\delta_i$, the group $G/H$ is cyclic of
order $\ell$, and its generator acts on $\C X_1\oplus\C X_2\oplus\C X_3$
by $\operatorname{diag}(\varepsilon^{w_1},\varepsilon^{w_2},\varepsilon^{w_3})$,
where $\varepsilon=\xi^P$ is a primitive $\ell$-th root of unity. This
action is faithful and contains no pseudoreflections.
\end{lemma}

\begin{proof}
Let $\{i,j,m\}=\{1,2,3\}$. By definition $h_j$ and $h_m$ divide $a_i$
and $k$, and every common divisor of $h_j$ and $h_m$ divides
$a_1,a_2,a_3$ and $k$. By \eqref{eq:norm}, $\gcd(h_j,h_m)=1$, hence
$h_jh_m\mid a_i$ and $w_i=a_i/(h_jh_m)$ is an integer. The same
argument shows that $h_1,h_2,h_3$ are pairwise coprime divisors of $k$,
so $P\mid k$. The degree of $X_i$ is $h_ia_i/k=\delta_i$. By the proof of
Lemma~\ref{lem:gor}, $|G/H|=k/P=\ell$, the class of $g_1$ generates
$G/H$ and multiplies $X_i$ by $\xi^{a_ih_i}=\xi^{Pw_i}=\varepsilon^{w_i}$,
and the action is faithful without pseudoreflections.
\end{proof}

\begin{theorem}\label{thm:r3}
Let $r=3$. The ring $R_{\ba,k}$ is a complete intersection if and only
if either $\ell=1$, or, after a permutation of the indices,
\begin{equation}\label{eq:r3ci}
  \ell\mid w_3\qquad\text{and}\qquad \ell\mid w_1+w_2 .
\end{equation}
In this case $F_{\ba,k}$ is given as follows. If $\ell=1$, then
$\delta_i=w_i$ and
\[
  F_{\ba,k}(s)=\zeta(w_1s)\,\zeta(w_2s)\,\zeta(w_3s).
\]
If $\ell\ge2$ and \eqref{eq:r3ci} holds, then $\delta_3$ and
$d=(w_1+w_2)/\ell$ are positive integers and
\[
  F_{\ba,k}(s)=\frac{\zeta(\delta_3s)\,\zeta(w_1s)\,\zeta(w_2s)\,\zeta(ds)}
  {\zeta((w_1+w_2)s)} .
\]
\end{theorem}

\begin{proof}
\emph{Sufficiency.} If $\ell=1$, then $H=G$ and
$R_{\ba,k}=S^H=\C[X_1,X_2,X_3]$ is a polynomial ring with generators of
degrees $\delta_i=w_i$. Let $\ell\ge2$ and let \eqref{eq:r3ci} hold. Then
$X_3$ is invariant and the generator of $G/H$ acts on $(X_1,X_2)$ by
$\operatorname{diag}(\varepsilon^{w_1},\varepsilon^{-w_1})$. If
$\ell\mid tw_1$, the element with parameter $t$ also fixes $X_2$ and
$X_3$, hence is trivial by faithfulness; thus $\gcd(w_1,\ell)=1$ and
$\varepsilon^{w_1}$ is a primitive $\ell$-th root of unity. As in the
proof of Theorem~\ref{thm:criterion}(iii),
\[
  R_{\ba,k}=\C[X_3,X_1^\ell,X_2^\ell,X_1X_2]\cong
  \C[X_3,U,V,W]/(W^\ell-UV),
\]
a hypersurface. The generators have degrees $\delta_3=w_3/\ell$,
$\ell\delta_1=w_1$, $\ell\delta_2=w_2$, $\delta_1+\delta_2=d$, and the
relation has degree $\ell d=w_1+w_2$. Formula \eqref{eq:koszul},
Lemma~\ref{lem:hilb} and the Euler product \eqref{eq:euler} give the
stated expressions for $F_{\ba,k}$.

\emph{Necessity.} Let $R_{\ba,k}$ be a complete intersection. Then it is
a Gorenstein ring \cite[\S\,3.1]{BH93}, and by the proof of
Lemma~\ref{lem:gor} the group $G/H$ acts on
$\C X_1\oplus\C X_2\oplus\C X_3$ as a finite cyclic subgroup of
$\mathrm{SL}(3,\C)$, with $(S^H)^{G/H}=R_{\ba,k}$ a complete
intersection. By Watanabe's classification \cite[Theorem~2.1]{Wat80}
(see also \cite[Theorem~5.3]{DHZ98}), $G/H$ is conjugate in
$\mathrm{SL}(3,\C)$ to the group $G_{\mathcal D}$ of a special datum
$\mathcal D=(\mathcal D,w)$ with respect to $3$. Here $\mathcal D$ is a
family of non-empty subsets of $\{1,2,3\}$ containing all singletons,
any two members of which are either disjoint or nested; $G_{\mathcal D}$
is generated by the matrices having a primitive $w(J_1)$-th root of
unity in position $i$, its inverse in position $j$ and $1$ elsewhere,
where $i\in J_1$, $j\in J_2$, and $J_1\ne J_2$ are maximal proper
members of $\mathcal D$ contained in a common member $J$, with
$w(J_1)=w(J_2)\ge2$. Besides the singletons, $\mathcal D$ may contain at
most one two-element set and possibly $\{1,2,3\}$. If
$\{1,2,3\}\in\mathcal D$, then its maximal proper members are either the
three singletons or a two-element set and a singleton; in both cases one
of them is a singleton $\{m\}$, and, writing $\{i,j,m\}=\{1,2,3\}$, the
group $G_{\mathcal D}$ contains the two generators with $\zeta_w$ in
position $i$ (respectively $j$) and $\zeta_w^{-1}$ in position $m$,
$w\ge2$. They span a subgroup isomorphic to $(\Z/w\Z)^2$, which is not
cyclic. Hence
$\{1,2,3\}\notin\mathcal D$. If $\mathcal D$ consists of singletons
only, $G_{\mathcal D}$ is trivial and $\ell=1$. Otherwise
$\mathcal D=\{\{1\},\{2\},\{3\},\{i,j\}\}$ and $G_{\mathcal D}$ is
generated by a matrix with eigenvalues $\zeta,\zeta^{-1},1$. The
generator of $G/H$ is conjugate to an element of $G_{\mathcal D}$, so
one of its eigenvalues $\varepsilon^{w_i}$ equals $1$ and the other two
are mutually inverse. This is \eqref{eq:r3ci} up to a permutation.
\end{proof}

\begin{example}
For $(1,2,3;2)$ we have $h_i=1$, $\ell=2$, $(w_1,w_2,w_3)=(1,2,3)$; the
second weight is even and $1+3\equiv0\pmod 2$. With $\delta_2=1$,
$d=2$ Theorem~\ref{thm:r3} gives
$\zeta^2(s)\zeta(2s)\zeta(3s)/\zeta(4s)$, in accordance with
Example~\ref{ex:123}. For $(1,1,2;2)$ it gives $\zeta^4(s)/\zeta(2s)$.
\end{example}

\begin{remark}
We compared the condition of Theorem~\ref{thm:r3} with a direct
computation of minimal generators and relations of $R_{\ba,k}$ (in
\textsc{Singular}) for $2\le k\le8$, $a_i\le10$, and the formula for
$F_{\ba,k}$ with the values $\rho_\ba(k\alpha)$, $\alpha\le36$, for all
$2639$ triples with a complete intersection ring, $2\le k\le12$,
$a_i\le18$; no discrepancies were found.
\end{remark}

\begin{proposition}\label{prop:r3k2}
For $r=3$ and $k=2$ the three properties of
Theorem~\ref{thm:criterion} are equivalent.
\end{proposition}

\begin{proof}
By Theorem~\ref{thm:criterion}(i),(ii) it suffices to show that a
Gorenstein ring $R_{\ba,2}$ is a complete intersection. If all $a_i$ are
odd, then $h_i=1$ and $\sum_ia_ih_i$ is odd, so the ring is not
Gorenstein. If exactly one exponent, say $a_3$, is even, then $h_i=1$,
$\ell=2$, $w_i=a_i$, and \eqref{eq:r3ci} holds. If two exponents, say
$a_2$ and $a_3$, are even, then $h_1=2$ and $\ell=1$. In both cases
Theorem~\ref{thm:r3} applies.
\end{proof}

For $r\ge4$ the equivalence fails already for $k=2$
(Proposition~\ref{prop:family}). For prime $k$ we obtain the following
partial answer to the question whether zeta-factorizability implies the
complete intersection property.

\begin{proposition}\label{prop:r3prime}
Let $r=3$ and let $k=p$ be prime.
\begin{enumerate}
\item[\textup{(i)}] If $p$ divides at least one of $a_1,a_2,a_3$, then
the complete intersection property, zeta-factorizability and the
Gorenstein property are equivalent.
\item[\textup{(ii)}] If $p$ divides none of $a_1,a_2,a_3$, then
$R_{\ba,p}$ is not a complete intersection. If moreover the tuple is
zeta-factorizable, then $p\mid a_1+a_2+a_3$ and $a_1+a_2+a_3\ge2p$;
in the case $a_1+a_2+a_3=2p$ one has $N_{\ba,p}=\Phi_p^2$.
\item[\textup{(iii)}] If $p\ge5$, $p$ divides none of $a_1,a_2,a_3$ and
the tuple is zeta-factorizable, then $a_1+a_2+a_3\ge3p$.
\end{enumerate}
\end{proposition}

\begin{proof}
(i) If $p$ divides two exponents, say $a_2,a_3$, then $p\nmid a_1$ by
\eqref{eq:norm}, $h_1=p$ and $\ell=1$, so $R_{\ba,p}$ is a polynomial
ring. Let $p\mid a_3$ and $p\nmid a_1a_2$. Then $h_i=1$, $\ell=p$,
$w_i=a_i$, and the Gorenstein condition $p\mid a_1+a_2+a_3$ of
Lemma~\ref{lem:gor} is equivalent to \eqref{eq:r3ci}. Hence a Gorenstein
ring is a complete intersection by Theorem~\ref{thm:r3} (only the
elementary sufficiency part is used), and the claim follows from
Theorem~\ref{thm:criterion}(i),(ii).

(ii) Now $g_i=h_i=1$ and $e_i=a_i$. For $1\le t<p$ none of the numbers
$ta_i$ is divisible by $p$, so no nontrivial element of $G$ has the
eigenvalue $1$, i.e.\ $\operatorname{rank}(\sigma-I)=3$ for
$\sigma\ne I$. By Theorem~KW, $R_{\ba,p}$ is not a complete
intersection. Let the tuple be zeta-factorizable. Then $R_{\ba,p}$ is
Gorenstein by Theorem~\ref{thm:criterion}(ii), i.e.\
$p\mid a_1+a_2+a_3$. The polynomial $Q(t)$ of Lemma~\ref{lem:rational}
is self-reciprocal of degree $(p-1)(a_1+a_2+a_3)$ with leading
coefficient $1$; this degree is divisible by $p$, hence
$\deg N_{\ba,p}=(p-1)(a_1+a_2+a_3)/p$. Moreover
$N_{\ba,p}(1)=p^2$ by Lemma~\ref{lem:rational}. For $m\ge2$ one has
$\Phi_m(1)=q$ if $m$ is a power of a prime $q$, and $\Phi_m(1)=1$
otherwise. Therefore a product of cyclotomic polynomials with value $p^2$
at $u=1$ contains exactly two factors of the form $\Phi_{p^\alpha}$,
$\alpha\ge1$, and its degree is at least $2\varphi(p)=2(p-1)$. This
excludes $a_1+a_2+a_3=p$. If $a_1+a_2+a_3=2p$, then
$\deg N_{\ba,p}=2(p-1)$; since $\varphi(p^\alpha)\ge p(p-1)>2(p-1)$ for
$\alpha\ge2$ and $p\ge3$, the only possibility is $N_{\ba,p}=\Phi_p^2$.
(For $p=2$ the case does not occur, since three odd numbers have an odd
sum.)

(iii) By (ii) it suffices to show that $N_{\ba,p}\ne\Phi_p^2$ when
$a_1+a_2+a_3=2p$. The coefficients of
$\Phi_p^2=(1+u+\dots+u^{p-1})^2$ at $u$ and $u^2$ are $2$ and $3$. By
Lemma~\ref{lem:rational} the coefficient of $u^e$ in $N_{\ba,p}$ is the
number $q_{pe}$ of triples $(l_1,l_2,l_3)\in\{0,\dots,p-1\}^3$ with
$\sum_ia_il_i=pe$. Let $a_1\le a_2\le a_3$; we show that $q_p\ne2$ or
$q_{2p}\ge4$.

If $a_3<p$, then $a_1+a_2\ge p+1$, so a solution of
$\sum_ia_il_i=p$ has at most one nonzero $l_i$, and $a_il_i=p$ with
$1\le l_i\le p-1$, $p\nmid a_i$ is impossible. Thus $q_p=0$.

Let $a_3>p$, so $a_1+a_2\le p-1$. Then $l_3=0$ in every solution for
$p$, and $l_3\in\{0,1\}$ for $2p$. Assume $q_p=2$. If $a_1x+a_2y=p$ with
$x=0$ or $y=0$, then $a_2=1$ or $a_1=1$ and the other variable equals
$p$, which is excluded; hence $q_p$ counts the solutions with
$x,y\ge1$ (for them automatically $x,y\le p-1$). Since a solution
exists, $\gcd(a_1,a_2)=1$, and the two solutions are $(x_1,y_1)$ and
$(x_2,y_2)=(x_1+a_2,\,y_1-a_1)$. For $l_3=1$ the equation becomes
$a_1(l_1-1)+a_2(l_2-1)=0$; it has the solution $(1,1)$ and, if $a_1=1$,
also $(a_2+1,0)$ (note $a_2+1\le p-1$).

Let $a_1\ge2$. Every solution of $a_1x+a_2y=p$ with $x,y\ge1$ satisfies
$2x\le2(p-a_2)/a_1\le p-a_2<p$ and $2y\le2(p-a_1)/a_2\le p-a_1<p$.
Hence $(2x_1,2y_1)$, $(x_1+x_2,y_1+y_2)$, $(2x_2,2y_2)$ are three
distinct solutions of $a_1l_1+a_2l_2=2p$ in $\{0,\dots,p-1\}^2$, and
$q_{2p}\ge3+1=4$.

Let $a_1=1$. Then $q_p=\lfloor(p-1)/a_2\rfloor=2$, i.e.\
$(p-1)/3<a_2\le(p-1)/2$, whence $3a_2\ge p+1$ and $4a_2\le2p-2$. The
pairs $(2p-3a_2,3)$ and $(2p-4a_2,4)$ solve $l_1+a_2l_2=2p$ and lie in
$\{0,\dots,p-1\}^2$ because $p\ge5$. Together with the two solutions for
$l_3=1$ we get $q_{2p}\ge4$.

In all cases $N_{\ba,p}\ne\Phi_p^2$. The bound $q_{2p}\ge4$ is attained,
e.g., for $(1,2,7;5)$.
\end{proof}

\begin{remark}\label{rem:r3prime}
The assumption $p\ge5$ in Proposition~\ref{prop:r3prime}(iii) cannot
be dropped: for $(1,1,4;3)$ one has $a_1+a_2+a_3=6$ and
$N=(1+u+u^2)^2=\Phi_3^2$ (Example~\ref{ex:r3}). For $p\ge5$ the
remaining case is $a_1+a_2+a_3\ge3p$. Here the argument above does not
apply, since the conditions on the degree and on the value at $u=1$ no
longer determine $N_{\ba,p}$. For instance, if $a_1+a_2+a_3=tp$ with
$3\le t\le p$, then $\deg N_{\ba,p}=t(p-1)<p^2-1=\deg\Phi_p\Phi_{p^2}$,
so a cyclotomic $N_{\ba,p}$ must have the form $\Phi_p^2R$, where
$\deg R=(t-2)(p-1)$, $R(1)=1$ and $R$ has no factors $\Phi_{q^\beta}$;
the polynomial $R$ is not determined uniquely. We found no zeta-factorizable
triples with $p\nmid a_1a_2a_3$ among all triples with $a_i<5p$,
$a_i<4p$, $a_i<3p$, $a_i<2p$ for $p=5,7,11,13$ respectively.
\end{remark}

\begin{remark}\label{rem:linear}
For composite $k$ the arguments of Proposition~\ref{prop:r3prime} do
not apply directly, but the coefficient of $u$ still gives a simple
obstruction. For $m\ge2$ the coefficient of $u$ in $\Phi_m(u)$ equals
$-\mu(m)$; this follows by M\"obius inversion from
$\prod_{d\mid n,\,d>1}\Phi_d(u)=1+u+\dots+u^{n-1}$. Let $k\ge9$ be odd
and composite, $k=\prod_pp^{\alpha_p}$, and $\ba=(1,1,2k-2)$. Then
$g_i=h_i=1$ and $a_1+a_2+a_3=2k$, so $R_{\ba,k}$ is Gorenstein but, by
Theorem~\ref{thm:r3}, not a complete intersection. The coefficient of
$u$ in $N_{\ba,k}$ is the number of solutions of $l_1+l_2=k$ with
$0\le l_1,l_2\le k-1$, i.e.\ $k-1$. On the other hand, let $P$ be a
product of cyclotomic polynomials with $\deg P=2(k-1)$ and $P(1)=k^2$.
Then $P$ contains exactly $2\alpha_p$ factors of the form
$\Phi_{p^\beta}$ for every $p\mid k$; each of them has degree at least
$p-1$ and coefficient of $u$ at most $1$. Every other factor satisfies
$\Phi_m(1)=1$, and its coefficient of $u$ equals $1$ only if
$\mu(m)=-1$; then $m$ has at least three prime divisors and
$\varphi(m)\ge8$. Hence the coefficient of $u$ in $P$ is at most
\[
  2\Omega(k)+\frac{2(k-1)-2\sum_p\alpha_p(p-1)}{8},
\]
which is less than $k-1$ if and only if
$\sum_p\alpha_p(9-p)<3(k-1)$. Since $k$ is odd, the left-hand side is at
most $6\Omega(k)\le6\log_3k<3(k-1)$ for $k\ge9$. Therefore the tuple
$(1,1,2k-2;k)$ is not zeta-factorizable.
\end{remark}

\section{Asymptotic formulas}\label{sec:asympt}

For a tuple $\ba'=(a'_1,\dots,a'_q)$ of natural numbers put
$Z_{\ba'}(s)=\prod_{i=1}^q\zeta(a'_is)=\sum_{n\ge1}d(\ba';n)n^{-s}$.
Write
\[
  \sum_{n\le y}d(\ba';n)=M(\ba';y)+\Delta(\ba';y),\qquad
  M(\ba';y)=\sum_\rho\Res_{s=\rho}\frac{Z_{\ba'}(s)y^s}{s},
\]
where $\rho$ runs over the distinct points $1/a'_i$. The constant term
$Z_{\ba'}(0)=(-1/2)^q$ is not included in $M$. By $\theta(\ba')$ we
denote any exponent in $[0,1)$ for which
$\Delta(\ba';y)\ll y^{\theta(\ba')}$ for $y\ge1$
\cite{Kratzel,Ivic87}.

\begin{theorem}\label{thm:asympt}
\textup{(i)} Let $F_{\ba,k}(s)=Z_{\ba'}(s)W(s)$, where the Dirichlet
series $W(s)=\sum_{m\ge1}w(m)m^{-s}$ converges absolutely for
$\Re s>\sigma_W$, $0\le\sigma_W<1$. If
$\eta=\max(\theta(\ba'),\sigma_W)$, then for every $\varepsilon>0$
\begin{equation}\label{eq:asympt}
  S_{\ba,k}(x)=\sum_{\rho\in\{1/a'_i\},\,\rho>\eta}
  \Res_{s=\rho}\frac{F_{\ba,k}(s)x^s}{s}+O\bigl(x^{\eta+\varepsilon}\bigr).
\end{equation}

\textup{(ii)} For a zeta-factorizable tuple with
$F_{\ba,k}=\prod_j\zeta(js)^{c_j}$, in~(i) one may take (but need not,
see Remark~\ref{rem:choice}) the tuple $\ba'$ in which every $j$ with
$c_j>0$ is repeated $c_j$ times. In this case
$\sigma_W=1/j_*$, where $j_*=\min\{j:c_j<0\}$; if there are no
negative exponents, we take $\sigma_W=0$.

\textup{(iii)} For an arbitrary tuple with $c=\rho_\ba(k)\ge1$ we have
\[
  S_{\ba,k}(x)=xP_{c-1}(\log x)+O\bigl(x^{\max(\alpha_c,1/2)+\varepsilon}\bigr),
\]
where $P_{c-1}$ has degree $c-1$ with leading coefficient
$G_{\ba,k}(1)/(c-1)!$, and $\alpha_c<1$ is an admissible exponent for
the remainder $\Delta_c(x)\ll x^{\alpha_c}$ in the Piltz divisor
problem \cite[Ch.~13]{IvicBook}; $\alpha_1=0$.
\end{theorem}

\begin{proof}
(i) Since $F_{\ba,k}=Z_{\ba'}W$, Dirichlet convolution gives
\[
  S_{\ba,k}(x)=\sum_{m\le x}w(m)\bigl(M(\ba';x/m)+\Delta(\ba';x/m)\bigr).
\]
Since $x/m\ge1$ and $\theta(\ba')\le\eta$, the contribution of the
remainders is estimated as follows:
\[
  \sum_{m\le x}|w(m)|\Bigl(\frac xm\Bigr)^{\theta(\ba')}
  \le x^{\eta+\varepsilon}\sum_{m\le x}\frac{|w(m)|}{m^{\eta+\varepsilon}}
  \ll x^{\eta+\varepsilon},
\]
because the series $\sum_m|w(m)|m^{-\eta-\varepsilon}$ converges
($\eta+\varepsilon>\sigma_W$). The term $M(\ba';y)$ corresponding to a
pole $\rho$ of multiplicity $L$ has the form $y^\rho P_\rho(\log y)$,
where $\deg P_\rho=L-1$. If $\rho\le\eta$, then likewise
$\sum_{m\le x}|w(m)|(x/m)^\rho|P_\rho(\log(x/m))|\ll
x^{\eta+\varepsilon}$ (the powers of the logarithm are absorbed by the
factor $x^{\varepsilon/2}$), and the contribution of such a pole
belongs to the remainder.

Let $\rho>\eta$. Choose $0<\kappa<\rho-\sigma_W$ so that the circle
$|s-\rho|=\kappa$ contains no other poles of $Z_{\ba'}(s)/s$. On this
circle the series $W(s)=\sum_mw(m)m^{-s}$ converges absolutely and
uniformly, since $\Re s\ge\rho-\kappa>\sigma_W$. Therefore the
integration over the circle can be carried out termwise:
\[
  \Res_{s=\rho}\frac{Z_{\ba'}(s)W(s)x^s}{s}
  =\sum_{m\ge1}w(m)\Res_{s=\rho}\frac{Z_{\ba'}(s)(x/m)^s}{s}
  =\sum_{m\ge1}w(m)\Bigl(\frac xm\Bigr)^\rho P_\rho\Bigl(\log\frac xm\Bigr).
\]
The sum over $m\le x$ coincides with the contribution of the pole
$\rho$ to the convolution, so it remains to estimate the tail
$m>x$. Let $0<\delta<\min(\rho-\sigma_W,\varepsilon)$ and $v=m/x>1$.
We have $|P_\rho(\log(x/m))|\ll(1+\log v)^{L-1}$, and the function
$v^{-(\rho-\sigma_W-\delta)}(1+\log v)^{L-1}$ is bounded for $v\ge1$,
since $\rho-\sigma_W-\delta>0$. Therefore
\[
  \Bigl(\frac xm\Bigr)^\rho\Bigl|P_\rho\Bigl(\log\frac xm\Bigr)\Bigr|
  \ll\Bigl(\frac xm\Bigr)^{\sigma_W+\delta}\qquad(m>x),
\]
and
\[
  \sum_{m>x}|w(m)|\Bigl(\frac xm\Bigr)^\rho
  \Bigl|P_\rho\Bigl(\log\frac xm\Bigr)\Bigr|
  \ll x^{\sigma_W+\delta}\sum_{m\ge1}\frac{|w(m)|}{m^{\sigma_W+\delta}}
  \ll x^{\sigma_W+\delta}\le x^{\eta+\varepsilon}.
\]
Thus the contribution of a pole $\rho>\eta$ equals its residue up to
an error $O(x^{\eta+\varepsilon})$. Summation over all the poles
proves \eqref{eq:asympt}.

(ii) It suffices to put $W(s)=\prod_{c_j<0}\zeta(js)^{c_j}$; its series
converges absolutely to the right of $1/j_*$.

(iii) Apply (i) to $F_{\ba,k}=\zeta^cG_{\ba,k}$ with $\sigma_W=1/2$ and
$\ba'=(1,\dots,1)$ with $c$ ones. The pole $s=1$ has multiplicity $c$,
and the residue gives the stated polynomial.
\end{proof}

\begin{remark}\label{rem:choice}
The decomposition in~(i) is not unique. For example, for $(1,2,3;2)$
we have $F=\zeta^2(s)\zeta(2s)\zeta(3s)/\zeta(4s)$, i.e.\ $c_1=2$,
$c_2=c_3=1$, $c_4=-1$. The choice from~(ii) gives $\ba'=(1,1,2,3)$,
$W=1/\zeta(4s)$, $\sigma_W=1/4$ and
$\eta=\max(\theta(1,1,2,3),1/4)$; then the term with $x^{1/3}$ is
singled out if $\theta(1,1,2,3)<1/3$. One may also move $\zeta(3s)$
into $W$: $\ba'=(1,1,2)$, $W=\zeta(3s)/\zeta(4s)$, $\sigma_W=1/3$. The
term with $x^{1/3}$ is then not singled out, but only the estimate
$\theta(1,1,2)$ for the three-dimensional problem is needed; it is
exactly this choice that is used in Section~\ref{sec:example}. In
general, moving factors with large $j$ into $W$ decreases the
dimension of $\ba'$ and may improve the estimate of the remainder. If
$c=0$, then $F_{\ba,k}$ is regular for $\Re s>1/2$ and
$S_{\ba,k}(x)\ll x^{1/2+\varepsilon}$.
\end{remark}

\subsection{The summatory function of \texorpdfstring{$\Omega(\tau_{\ba,k}(n))$}{Omega(tau(a,k)(n))}}

Let $c=\rho_\ba(k)\ge1$. Then $\rho_\ba(k\alpha)\ge1$ for every
$\alpha\ge1$. Let $\Omega(v)$ denote the number of prime factors
counted with multiplicities, $\Omega(1)=0$. The function
$f(n)=\Omega(\tau_{\ba,k}(n))$ is additive, with
$f(p^\alpha)=\Omega(\rho_\ba(k\alpha))$. Put
\[
  A_{\ba,k}=\sum_p\sum_{\alpha\ge2}
  \Omega(\rho_\ba(k\alpha))(1-p^{-1})p^{-\alpha},
\]
and let $B$ be the Meissel--Mertens constant:
$\sum_{p\le x}p^{-1}=\log\log x+B+O(1/\log x)$.

\begin{corollary}\label{cor:omega}
If $c=1$, then
$\sum_{n\le x}\Omega(\tau_{\ba,k}(n))=A_{\ba,k}x+O(x^{1/2})$. If
$c\ge2$, then
\[
  \sum_{n\le x}\Omega(\tau_{\ba,k}(n))=\Omega(c)\,x\log\log x
  +\Bigl[\Omega(c)\Bigl(B-\sum_pp^{-2}\Bigr)+A_{\ba,k}\Bigr]x
  +O\Bigl(\frac{x}{\log x}\Bigr).
\]
\end{corollary}

\begin{proof}
By additivity the sum equals
$\sum_{p^\alpha\le x}f(p^\alpha)\bigl([x/p^\alpha]-[x/p^{\alpha+1}]\bigr)$,
where $[y]$ is the integer part of $y$. The terms with $\alpha=1$ give
$\Omega(c)x\bigl(\log\log x+B-\sum_pp^{-2}\bigr)+O(x/\log x)$ by
Mertens' formula; for $c=1$ their contribution is identically zero. For
$\alpha\ge2$ we have $f(p^\alpha)\ll\log(\alpha+1)$, since
$\rho_\ba(k\alpha)\le(k\alpha+1)^r$. The number of pairs
$p^\alpha\le x$, $\alpha\ge2$, is $O(x^{1/2}/\log x)$, so the error of
replacing the integer parts is $O(x^{1/2})$. The tail
$x\sum_{\alpha\ge2,\,p^\alpha>x}\log(\alpha+1)p^{-\alpha}$ is also
$O(x^{1/2})$. Hence the contribution of these powers equals
$A_{\ba,k}x+O(x^{1/2})$.
\end{proof}

\begin{remark}\label{rem:c1}
For $c=1$ the function $\tau_{\ba,k}$ belongs to the class $B_1$ of
\cite{Sin26}. The linear main term of the sum
$\sum_{n\le x}\Omega(b(n))$ for this class was obtained in
\cite[Theorem~1]{Sin26}; Corollary~\ref{cor:omega} gives, for our
family, an explicit constant and an estimate of the remainder.
Moreover, $\psi(\alpha)=\rho_\ba(k\alpha)$ is non-decreasing: adding a
fixed solution $\bm^0$ of the equation $\sum_ia_im_i=k$ defines an
injection from the set of solutions for $k\alpha$ into the set for
$k(\alpha+1)$. The function is unbounded, since
$\rho_\ba(ka_1a_2t)\ge kt+1$. Hence there exists $\alpha_0\ge2$ for which
$\psi(1)=\dots=\psi(\alpha_0-1)=1$, while $\psi(\alpha)\ge2$ for $\alpha\ge\alpha_0$.
This allows one to apply \cite[Theorem~1]{Bor17} to the number of
$n\in(x,x+y]$ with a prescribed value of $\tau_{\ba,k}(n)$. For
$c\ge2$ the main term in Corollary~\ref{cor:omega} is of order
$x\log\log x$.
\end{remark}

\section{Example: \texorpdfstring{$\ba=(1,2,3)$, $k=2$}{a=(1,2,3), k=2}}\label{sec:example}

Let $\tau(n)$ denote the number of representations
$n^2=n_1n_2^2n_3^3$. By Example~\ref{ex:123} we have
$F(s)=\zeta^2(s)H(s)$, where
\[
  H(s)=\frac{\zeta(2s)\zeta(3s)}{\zeta(4s)},\qquad
  C_{1/2}=\frac{\zeta^2(1/2)\zeta(3/2)}{\zeta(2)}.
\]

\begin{theorem}\label{thm:example}
Let $\theta<1/2$ and $\Delta(1,1,2;y)\ll y^\theta$,
$\eta=\max(\theta,1/3)$. For every $\varepsilon>0$
\begin{equation}\label{eq:example}
  \sum_{n\le x}\tau(n)=x\bigl[(\log x+2\gamma-1)H(1)+H'(1)\bigr]
  +C_{1/2}\,x^{1/2}+O\bigl(x^{\eta+\varepsilon}\bigr).
\end{equation}
Here $\gamma$ is Euler's constant. In particular, for any sufficiently
small $\delta>0$ one may take $\theta=3/8+\delta$ or
$\theta=47/131+\delta$; correspondingly, the remainder in
\eqref{eq:example} is $O(x^{3/8+\varepsilon})$ or
$O(x^{47/131+\varepsilon})$.
\end{theorem}

\begin{proof}
In Theorem~\ref{thm:asympt}(i) take $\ba'=(1,1,2)$,
$W(s)=\zeta(3s)/\zeta(4s)$, $\sigma_W=1/3$. The function
$Z_{\ba'}(s)=\zeta^2(s)\zeta(2s)$ has a double pole at $1$ and a simple
one at $1/2$; both are to the right of $\eta$. At $s=1$ put $z=s-1$.
The expansions $\zeta^2(s)=z^{-2}+2\gamma z^{-1}+O(1)$,
$x^s/s=x\bigl[1+(\log x-1)z+O_x(z^2)\bigr]$ and
$H(s)=H(1)+H'(1)z+O(z^2)$ give the first term of
\eqref{eq:example}. At $s=1/2$ the residue of $\zeta(2s)$ equals
$1/2$; it is cancelled by the factor $1/s=2$. This yields
$C_{1/2}x^{1/2}$. The estimate
$\Delta(1,1,2;y)\ll y^{3/8}\log y$ is given in
\cite[Theorem~4.3.1]{SinDiss}, and
$\Delta(1,1,2;y)\ll y^{47/131+\delta}$ was proved in
\cite[Theorem~1]{Wu98}.
\end{proof}

\begin{remark}
The problem of the average number of unitary factors of finite abelian
groups is connected with the estimate of $\Delta(1,1,2;x)$ \cite{Wu98};
further refinements for the group problem are given in
\cite{ZhaiCao98,Zhai00,Liu10}, in particular the exponent $63/178$ in
\cite{Liu10}. Every admissible estimate for $\Delta(1,1,2;x)$ itself
with $\theta\ge1/3$ gives the remainder $O(x^{\theta+\varepsilon})$
in \eqref{eq:example}. For the analysis of the pole $s=1/3$ one should
consider $\ba'=(1,1,2,3)$ and $W=1/\zeta(4s)$ with $\sigma_W=1/4$. If
the remainder estimate in this decomposition allows $\eta<1/3$, the
contribution of the pole equals $C_{1/3}x^{1/3}$, where
$C_{1/3}=\zeta^2(1/3)\zeta(2/3)/\zeta(4/3)$.
\end{remark}

\begin{remark}
In \cite{SinDiss} the main term was written in the form
$(x\log x+2\gamma x)H(1)+2C_{1/2}x^{1/2}$. The expansion at $s=1$ in
the proof of Theorem~\ref{thm:example} adds to this expression the
term $\bigl(H'(1)-H(1)\bigr)x$; at $s=1/2$ the coefficient must be
$C_{1/2}$ rather than $2C_{1/2}$. Both corrections follow from the
residues of $F(s)x^s/s$.
\end{remark}

\section{Discussion}\label{sec:discussion}

\textbf{The criterion for $r\ge3$.} By Theorem~\ref{thm:criterion} the
class of zeta-factorizable tuples contains the class of complete
intersections and is contained in the class of tuples with a
Gorenstein ring. Lemma~\ref{lem:rational} reduces the classification
to the question of the cyclotomicity of the $k$-section of
$\prod_iQ_i(t)$. For $r=3$ the complete intersection case is described
by Theorem~\ref{thm:r3}, and the gap to zeta-factorizability is closed
for $k=2$ and, for prime $k\ge5$, reduced to triples with
$k\nmid a_1a_2a_3$ and $a_1+a_2+a_3\ge3k$
(Proposition~\ref{prop:r3prime}). For composite $k$ the gap is
genuine: among the triples with $2\le k\le12$, $a_i\le18$,
zeta-factorizable triples whose rings are not complete intersections
occur exactly for $k\in\{3,4,6,8,9,12\}$. Besides shifts of the grading
as in Example~\ref{ex:r3}, for instance $(1,3,12;9)$ with
$N=(1+u+u^2)^2$, there are examples of a different nature, such as
$(1,8,15;12)$ with $N=\Phi_3\Phi_4^2$: here the group contains no
pseudoreflections and satisfies the condition of Theorem~KW, but
condition \eqref{eq:r3ci} fails. Among the tuples with $r\le5$,
$2\le k\le8$, $a_i\le12$, such tuples occur only for
$k\in\{2,3,4,6,8\}$. In the case where the group contains no pseudoreflections and
$R_{\ba,k}$ is not a complete intersection, all our data support the
following statement.

\begin{conjecture}\label{conj:r3}
Let $r=3$, $k\ge4$ and $\gcd(a_i,k)=1$ for $i=1,2,3$. Then the tuple
$(\ba;k)$ is not zeta-factorizable.
\end{conjecture}

For even $k$ the conjecture is trivial: all $a_i$ are odd, so
$\sum_ia_ih_i=a_1+a_2+a_3$ is odd and the ring is not Gorenstein. For
$k=3$ it fails, as $(1,1,4;3)$ shows. For prime $k=p\ge5$ it is exactly
the remaining case of Proposition~\ref{prop:r3prime}, which proves it
for $a_1+a_2+a_3\le2p$. For odd composite $k$ even the case
$a_1+a_2+a_3=k$ is not excluded by the degree argument (for $k=9$ the
polynomial $\Phi_3^4$ has degree $8$ and value $81$ at $u=1$).
Remark~\ref{rem:linear} proves the conjecture for the family
$(1,1,2k-2;k)$. We verified it for all $12\,243$ Gorenstein triples with
$4\le k\le30$, $a_i<80$ and $\deg N_{\ba,k}\le80$, for all triples with
$a_1+a_2+a_3=2k$ and odd composite $k\le35$, and for all triples with
$a_1+a_2+a_3=k$ and odd composite $k\le81$. Moreover, for prime $k=p\le11$
and $a_1+a_2+a_3=tp$, $3\le t\le7$, the largest modulus of a root of
$N_{\ba,p}$ is at least $1.06$, so these polynomials stay away from
products of cyclotomic polynomials. More generally, does the
complete intersection property follow from zeta-factorizability for
every $r$ and every prime $k\ge5$?

\textbf{Tuples with a natural boundary.} For non-zeta-factorizable
tuples with $c\ge1$, Theorem~\ref{thm:asympt}(iii) singles out the main
term $xP_{c-1}(\log x)$. Singling out the secondary terms requires
control of the singularities in the strip $0<\Re s\le1/2$ and
estimates of the Dirichlet series in it. An example of applying
information on the zeros of the zeta function to a related problem for
$d(n^2)$ is given in \cite{VS26}.

\textbf{Analogues over algebraic number fields.} In the ring of
integers of a number field $K$, the number of representations
$\mathfrak a^k=\prod_i\mathfrak a_i^{a_i}$ by nonzero integral ideals
is a multiplicative function of the ideal $\mathfrak a$. Unique
factorization into prime ideals gives the same local factor
$h_{\ba,k}\bigl((N\mathfrak p)^{-s}\bigr)$. For zeta-factorizable
tuples we thereby obtain $\prod_j\zeta_K(js)^{c_j}$ with the same
exponents; the algebraic conditions of Theorem~\ref{thm:criterion}
are unchanged. The asymptotic problem reduces to asymmetric divisor
problems over $K$. Whether the natural boundary persists for the
remaining tuples is not investigated here; on the continuation of
related Euler products see \cite{Dah52,BEL}. For the Gaussian integers,
divisor problems in progressions, sectors and with Kloosterman-sum
weights were considered in \cite{Sin01a,Sin01b,VVV25}.

\section*{Declaration of competing interest}
The authors declare that they have no known competing financial interests
or personal relationships that could have appeared to influence the work
reported in this paper.

\section*{Funding}
This research did not receive any specific grant from funding agencies in
the public, commercial, or not-for-profit sectors.

\section*{Data availability}
No data was used for the research described in the article. The
computer programs used for the numerical checks in Sections~\ref{sec:r3}
and~\ref{sec:discussion} are available from the authors upon request.

\end{document}